\documentclass[11pt,a4paper]{article}
\usepackage[T1]{fontenc}
\usepackage[margin=26mm,top=23mm,bottom=24mm]{geometry}
\usepackage{amsmath,amssymb,amsthm,mathtools}
\numberwithin{equation}{section}
\usepackage{lmodern,microtype,tikz,booktabs,float}
\usepackage[hidelinks]{hyperref}
\newtheorem{theorem}{Theorem}
\newtheorem{lemma}[theorem]{Lemma}

\theoremstyle{definition}
\newtheorem{definition}{Definition}
\newtheorem{remark}{Remark}

\newcommand{\one}{\mathbf 1}
\newcommand{\Hom}{\operatorname{Hom}}
\newcommand{\End}{\operatorname{End}}

\newcommand{\tr}{\operatorname{tr}}
\newcommand{\HH}{\mathcal H}
\newcommand{\M}{\mathcal M}
\newcommand{\Om}{\Omega}
\newcommand{\ip}[2]{\langle #1,#2\rangle}
\newcommand{\ketproj}[1]{|#1\rangle\langle #1|}

\newcommand{\wysiwygpair}[1]{\vcenter{\hbox{%
\begin{tikzpicture}[scale=0.4, line cap=round]
  \draw (0.5,0.5) -- (0,0);
  \draw (0.5,0.5) -- (1,0);
  \draw (2.5,0.5) -- (2,0);
  \draw (2.5,0.5) -- (3,0);
  \draw (1.5,1.5) -- (0.5,0.5);
  \draw (1.5,1.5) -- (2.5,0.5);
  \draw (1.5,-0.5) -- (1,0);
  \draw (1.5,-0.5) -- (2,0);
  \draw (2,-1) -- (1.5,-0.5);
  \draw (2,-1) -- (3,0);
  \draw (1.5,-1.5) -- (0,0);
  \draw (1.5,-1.5) -- (2,-1);
  \coordinate (upperroot) at (1.5,1.5);
  \coordinate (lowerroot) at (1.5,-1.5);
  #1
\end{tikzpicture}}}}
\newcommand{\webpic}[1]{\begin{tikzpicture}[baseline=-.5ex,
  x=.79cm,y=.79cm,line width=.85pt,line cap=round,line join=round]
  \path[use as bounding box] (-.05,-.56) rectangle (1.05,.56);
  #1\end{tikzpicture}}
\newcommand{\splitweb}{\webpic{\draw (.5,-.5)--(.5,-.02)--(0,.5)
  (.5,-.02)--(1,.5);}}
\newcommand{\mergeweb}{\webpic{\draw (0,-.5)--(.5,.02)--(.5,.5)
  (.5,.02)--(1,-.5);}}
\newcommand{\digonweb}{\webpic{\draw (.5,-.5)--(.5,-.28)
  .. controls (.10,-.18) and (.10,.18) .. (.5,.28)
  .. controls (.90,.18) and (.90,-.18) .. (.5,-.28);
  \draw (.5,.28)--(.5,.5);}}
\newcommand{\strandweb}{\webpic{\draw (.5,-.5)--(.5,.5);}}
\newcommand{\triangleweb}{\webpic{
  \draw (.5,-.30)--(.18,.22)--(.82,.22)--cycle;
  \draw (.5,-.50)--(.5,-.30) (.18,.22)--(0,.50) (.82,.22)--(1,.50);}}
\newcommand{\rungweb}{\webpic{\draw (0,-.5)--(0,.5) (1,-.5)--(1,.5)
  (1,-.18)--(0,.18);}}
\newcommand{\channelweb}{\webpic{\draw (0,-.5)--(.5,-.15)--(1,-.5)
  (.5,-.15)--(.5,.15) (0,.5)--(.5,.15)--(1,.5);}}
\newcommand{\cupcapweb}{\webpic{\draw (0,-.5) .. controls (.12,-.05) and (.88,-.05) .. (1,-.5)
  (0,.5) .. controls (.12,.05) and (.88,.05) .. (1,.5);}}
\newcommand{\parallelweb}{\webpic{\draw (0,-.5)--(0,.5) (1,-.5)--(1,.5);}}
\newcommand{\basisone}{\webpic{\draw (.5,-.5)--(.5,-.24)--(0,.5)
  (.5,-.24)--(.74,.11)--(.5,.5) (.74,.11)--(1,.5);}}
\newcommand{\basistwo}{\webpic{\draw (.5,-.5) .. controls (.5,-.06) and (0,-.06) .. (0,.5);
  \draw (.5,.5) .. controls (.5,-.03) and (1,-.03) .. (1,.5);}}
\newcommand{\basisthree}{\webpic{\draw (.5,-.5) .. controls (.5,-.06) and (1,-.06) .. (1,.5);
  \draw (0,.5) .. controls (0,-.03) and (.5,-.03) .. (.5,.5);}}
\makeatletter
\newcommand{\address}[1]{%
  \g@addto@macro\@author{\\[.4ex]\small\shortstack[c]{#1}}}
\newcommand{\email}[1]{%
  \g@addto@macro\@author{\\\small\href{mailto:#1}{\nolinkurl{#1}}}}
\makeatother

\title{Irreducibility of Thompson group $F$ representations
from quantum $SO(3)$ categories}
\author{Valeriano Aiello}
\address{Dipartimento di Matematica, Universit\`a di Roma Sapienza\\
  P.le Aldo Moro 5, 00185 Roma, Italy\\
  \url{https://github.com/valerianoaiello}}
\email{valerianoaiello@gmail.com}
\date{}
\begin{document}
\maketitle
\begin{abstract}
Vaughan Jones's machinery associates a unitary representation of Thompson's group $F$ to the normalized trivalent vertex of a unitary quantum $SO(3)$ category. When the loop parameter $d$ is at least $2$, the through-string vacuum generates an irreducible subrepresentation. Two such subrepresentations are unitarily equivalent if and only if the corresponding categories have the same loop parameter.
\end{abstract}

\section*{Introduction}

Jones introduced a method for constructing unitary representations of Thompson's groups $F$ and $T$ from subfactor planar algebras \cite{JonesUnitary}. A normalized element of the planar algebra gives an isometry for each refinement of a dyadic partition. The group acts on the Hilbert space obtained by taking the inductive limit over these partitions. Jones subsequently extended the method and gave it a categorical formulation \cite[\S2]{JonesNoGo}. In the case of $F$, a functor from the category of planar binary forests to Hilbert spaces and isometries determines a unitary representation of the group of fractions.

Some of these representations go by the name \emph{Wysiwyg representations} (``what you see is what you get''). This is a reference
to the fact that the vacuum coefficient of $g\in F$ can be read directly from its tree pair \cite[Proposition~3.1, p.~417]{Jones}. Two families arise from different choices of vacuum. The vacuum is the normalized cup $\Psi$ at the two-leaf tree for $\pi_{\one}$ and the through-string $\Om$ at the one-leaf tree for $\pi_X$. The same four-leaf pair illustrates both evaluations.
\[
 \left\langle \pi_{\one}\!\left(\wysiwygpair{}\right)\Psi,\Psi\right\rangle
   = \frac{1}{d}\,\wysiwygpair{},
 \qquad
 \left\langle \pi_X\!\left(\wysiwygpair{
    \draw (upperroot) -- ++(0,.42) (lowerroot) -- ++(0,-.42);
 }\right)\Om,\Om\right\rangle
   = \frac{1}{d}\,\wysiwygpair{
    \draw (upperroot) .. controls +(0,.78) and +(-.68,0) .. (2.65,2.14)
      .. controls +(.68,0) and +(0,.68) .. (3.57,1.36)
      -- (3.57,-1.36)
      .. controls +(0,-.68) and +(.68,0) .. (2.65,-2.14)
      .. controls +(-.68,0) and +(0,-.78) .. (lowerroot);
 } .
\]
On the right of the first identity the bivalent roots represent the cup $\eta$ and its adjoint $\eta^*$. Since $\Psi=d^{-1/2}\eta$, the two vacuum factors give the prefactor $1/d$, where $d$ is the loop parameter. In the second identity an exterior edge joins the two trivalent roots, and division by $d$ gives the normalized trace \cite[Figure~3.1]{AJ}.

Jones classified the cyclic representations generated by $\Psi$, proving irreducibility and mutual inequivalence for distinct loop parameters \cite[Theorem~4.1, p.~418, and proof of Corollary~4.2, p.~424]{Jones}. Jones and the author studied the spectral measures of the through-string representations associated with the quantum $SO(3)$ trivalent categories of Morrison, Peters and Snyder \cite{AJ,MPS}. The goal of this paper is to attack the problem for the second family of representations.

At $d=2$, the first parameter treated here, the stabilizer of the cup vacuum $\Psi$ is the planar $3$-colorable subgroup $\mathcal E$, studied in joint work with T.~Nagnibeda \cite{ANplanar}. The irreducibility of the quasi-regular representation on $\ell^2(F/\mathcal E)$ follows from Jones's theorem \cite[Theorem~4.1, p.~418]{Jones}. For the through-string representation $\pi=\pi_X$, the vacuum stabilizer is Jones's $3$-colorable subgroup $\mathcal F$, \cite{AN}. In the Temperley--Lieb realization of \cite[\S4]{AJ}, the relation $d=\delta^2-1$ gives $\delta=\sqrt{3}$. At this parameter Ren's calculation gives $\ip{\pi(g)\Om}{\Om}=\mathbf{1}_{\mathcal F}(g)$, and Ren identified $\mathcal F$ with the Brown--Thompson group $F_4$, \cite[\S5.2]{Ren}. The assignment $\pi(g)\Om\mapsto\delta_{g\mathcal F}$ therefore identifies the cyclic representation with the quasi-regular representation of $F$ on $\ell^2(F/\mathcal F)$. Nagnibeda and the author proved that $\mathcal F$ equals its commensurator in $F$ and deduced that this representation is irreducible \cite[Theorem~2.10 and Corollary~2.11]{AN}. The main result of this article is the following.

\begin{theorem}\label{thm:main}
For each $d\in\{4\cos^2(\pi/k)-1:k=6,7,\ldots\}\cup[3,\infty)$, let $\pi$ be the Jones representation of $F$ associated with the unitary quantum $SO(3)$ category at loop parameter $d$. Write $\rho_d$ for its restriction to $H_\Om=\overline{\operatorname{span}}\{\pi(g)\Om:g\in F\}$, where $\Om$ is the through-string vacuum. 
Then each $\rho_d$ is irreducible and, for any two such parameters $d$ and $d'$, the representations $\rho_d$ and $\rho_{d'}$ are unitarily equivalent if and only if $d=d'$.
\end{theorem}

For $d>2$ the proof of irreducibility uses two fixed elements of $F$, each acting on a pair of adjacent leaves. The weak limits $P$ and $Q$ of their powers give a rank-one operator $QPQ$. Inequivalence for distinct parameters, including $d=2$, follows from Jones's weak limit theorem \cite[Theorem~5.1, p.~425]{Jones} and the vacuum coefficient computed in \cite[Example~4.1, p.~13]{AJ}.

\section{Thompson's group $F$ and Jones's construction}

Thompson's group $F$ consists of the increasing piecewise linear homeomorphisms of $[0,1]$ with finitely many dyadic breakpoints and slopes in $2^{\mathbb Z}$. For more information on $F$, the reader is referred to ~\cite{CFP} and ~\cite{Belk}. 

The tree description of $F$ uses finite partitions of $[0,1]$ into standard dyadic intervals. A standard dyadic interval of depth $k$ has the form
\[
  I_{k,a}=\left[\frac{a}{2^k},\frac{a+1}{2^k}\right],
  \qquad k=0,1,2,\ldots,\quad a\in\{0,\ldots,2^k-1\}.
\]
The binary trees considered here are finite rooted planar trees in which every vertex is either a leaf or has two children, one on the left and one on the right. Assign $[0,1]$ to the root. If a vertex has two children, assign the left half of its interval to the left child and the right half to the right child. The path from the root to a vertex records its binary address, with $0$ for a left turn and $1$ for a right turn. For $k\geq 1$, the address of $I_{k,a}$ is the binary expansion of $a$ written with exactly $k$ digits, including any leading zeros. The root has the empty address.

The leaf intervals, read from left to right, cover $[0,1]$ and have disjoint interiors. Conversely, a finite partition into standard dyadic intervals determines a unique tree. Starting at $[0,1]$, make the current interval a leaf if it belongs to the partition. Otherwise bisect it and repeat on both halves. Every partition interval properly contained in the current interval lies entirely in one of its two halves, so each bisection is forced. The process terminates when it reaches the maximum depth of the partition intervals. For example, bisecting $[0,1]$ and then its left half gives the leaves $00,01,1$, whose intervals are $[0,1/4]$, $[1/4,1/2]$ and $[1/2,1]$, respectively.

Two trees $s,t$ with the same number of leaves represent the element $t/s$ that maps each interval of $s$ affinely onto the corresponding interval of $t$. In our tree-pair diagrams the denominator $s$ is the domain tree, drawn above, and the numerator $t$ is the range tree, drawn below. For example, the element $A$ used below takes the leaves $0,10,11$ to $00,01,1$, respectively. Splitting corresponding leaves in both trees represents the same map. Every element of $F$ has such a tree pair, and two pairs represent the same element precisely when they have a common simultaneous refinement. To compose pairs, refine the middle trees until they agree. Then $(t/s)\circ(s/r)=t/r$.

Jones's categorical construction uses the same refinements to build a Hilbert space \cite[\S2]{JonesNoGo}. A binary forest $a:m\to n$ is an ordered list of $m$ trees with $n$ leaves in total. For two forests $a,b$, the tensor product $a\otimes b$ places $a$ to the left of $b$. Write $1$ for the one-leaf tree and $1^{\otimes k}$ for the identity forest on $k$ leaves (the empty forest when $k=0$). The composite $b\circ a$ is obtained by stacking $b$ above $a$, with $a$ applied first. To form $a\circ s$ for a tree $s$ with $m$ leaves, attach the $i$th root of $a$ to the $i$th leaf of $s$, counting from the left. In the example below, the forest $a$ (in blue) splits only the right leaf of $s$.
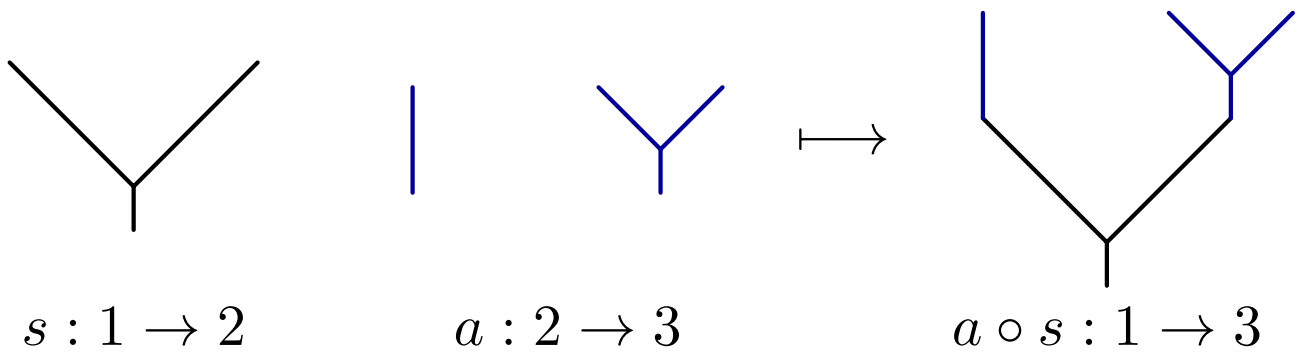
\[
\begin{tikzpicture}[x=.82cm,y=.82cm,line cap=round,line join=round,line width=.8pt,
  pics/base tree/.style={code={
    \draw (1,-1.35)--(1,-1);
    \draw (1,-1)--(0,0) (1,-1)--(2,0);}},
  pics/refining forest/.style={code={
    \draw[blue!60!black] (0,0)--(0,.85) (2,0)--(2,.35);
    \draw[blue!60!black] (2,0.35)--(1.5,0.85) (2,0.35)--(2.5,0.85);}}]
  \pic at (0,.45) {base tree};
  \pic at (3.25,-.60) {refining forest};
  \node at (6.72,-.20) {$\longmapsto$};
  \pic at (7.85,0) {base tree};
  \pic at (7.85,0) {refining forest};
  \node at (1,-1.68) {$s:1\to2$};
  \node at (4.50,-1.68) {$a:2\to3$};
  \node at (8.85,-1.68) {$a\circ s:1\to3$};
\end{tikzpicture}
\]
Suppose a functor $\Phi$ assigns a Hilbert space $\Phi(n)$ to $n$ and an isometry $\Phi(a):\Phi(m)\to\Phi(n)$ to each forest. A vector at a tree $s$ with $m$ leaves is specified by $x\in\Phi(m)$. The inductive limit identifies
\[
 [s,x]=[a\circ s,\Phi(a)(x)].
\]
Completing this space gives the Hilbert space of the representation. On a vector at its domain tree the action of a pair is particularly simple:
\[
 \pi(t/s)[s,x]=[t,x].
\]
For a vector at any other tree, first refine that tree and $s$ to a common tree, refining $t$ in parallel with $s$. The identification above makes the action independent of this choice. It preserves inner products, and the reversed pair gives its inverse, so the action is unitary.

In the present setting, $\Phi$ is the through-string functor $\Pi_R$ of \cite[\S3, Theorem~3.1]{AJ} with $R=Y$, the trivalent vertex of \cite[\S4]{AJ}. In tensor-category notation, $\Phi(n)=\Hom(X,X^{\otimes n})$. A split on the $i$-th leaf  acts on an output of a morphism $b$ by
\[
 b\longmapsto
 (1_X^{\otimes(i-1)}\otimes Y\otimes1_X^{\otimes(n-i)})\circ b,
\]
where $Y:X\to X^{\otimes2}$ is the trivalent isometry. The input strand $X$ is kept throughout. With the normalized trace used below, the identity strand $1_X$ at the one-leaf tree represents the unit vacuum vector $\Om$. For a tree $s$ with $n$ leaves, let $Y_s:X\to X^{\otimes n}$ be the morphism obtained by placing $Y$ at each internal vertex of $s$. Then $\Phi(s)(b)=Y_s\circ b$ for $b\in\End(X)$. In particular, $\Phi(s)(1_X)=Y_s$, so $\Om=[s,Y_s]$. We study the representation on the closed span of the $F$-orbit of this vacuum.

\begin{remark}
In the through-string construction each leaf contributes a tensor factor $X$. Brothier and Jones used the same functorial method to define and study the Pythagorean representations of Thompson's groups \cite{BJ}. In their construction a tree with $n$ leaves carries the direct sum $H^{\oplus n}$ of copies of a Hilbert space $H$. Given bounded operators $A,B$ on $H$ satisfying $A^*A+B^*B=1_H$, splitting a leaf applies the isometry $H\ni \xi\mapsto(A\xi,B\xi)\in H\oplus H$ to the corresponding summand.

Jones's categorical approach also inspired Brothier's theory of forest-skein groups, defined using coloured forests and skein relations. Among these groups, Brothier and Seelig found the first examples of finitely presented infinite simple groups that act faithfully on the circle by orientation-preserving homeomorphisms and admit only trivial actions by piecewise projective homeomorphisms of the real projective line \cite{BS}. Their construction gives infinitely many pairwise non-isomorphic groups with these properties.
\end{remark}

\section{Preliminaries on quantum  $SO(3)$ categories}
Let $X$ be the generating simple object in the unitary quantum $SO(3)$ trivalent category which was studied in \cite{MPS} and 
used in \cite{JonesNoGo, AJ} to produce representations of Thompson's group $F$. For the proof of Theorem~\ref{thm:main}, fix an admissible loop parameter $d>2$.
Read the diagrams from bottom to top. The vertex $Y:X\to X^{\otimes2}$ is an isometry, so a digon reduces to $1_X$. A triangular face reduces to a single vertex with the same three external strands and coefficient $t=(d-2)/(d-1)$ 
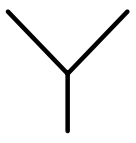



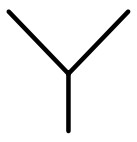
\[
 Y=\splitweb,\quad Y^*=\mergeweb,\qquad
 Y^*\circ Y=\digonweb=\strandweb=1_X,\qquad
 \triangleweb=t\,\splitweb .
\]
Write $\eta:\one\to X^{\otimes2}$ for the cup, $\varepsilon=\eta^*$ for the cap and $u=\eta/\sqrt d$ for the normalized cup. The \emph{cup projection} $e=u\circ u^*$ is the orthogonal projection onto the copy of the tensor unit in $X^{\otimes2}$ given by the isometry $u$. The operator $L$ also acts on $X^{\otimes2}$.
\[
 u=\frac{1}{\sqrt d}\,


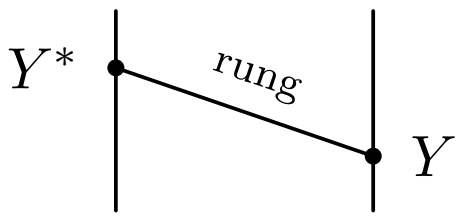
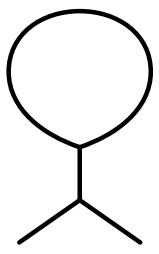
 \begin{tikzpicture}[baseline=(current bounding box.center),line width=.85pt,line cap=round]
   \draw (0,.48) .. controls (0,-.15) and (.78,-.15) .. (.78,.48);
 \end{tikzpicture}
 \qquad e=u\circ u^*=\frac1d\,\cupcapweb
 \qquad L=
\begin{tikzpicture}[baseline=(current bounding box.center),x=.92cm,y=.80cm,
                     line cap=round,line width=.7pt]
  \draw (0,0)--(0,1.65) (1.85,0)--(1.85,1.65);
  \draw (1.85,.45)--(0,1.18) node[midway,sloped,above,font=\scriptsize]{rung};
  \fill (1.85,.45) circle (1.6pt) node[right=3pt] {$Y$};
  \fill (0,1.18) circle (1.6pt) node[left=3pt] {$Y^*$};
\end{tikzpicture}\qquad
\eta^*\circ Y\circ Y^*=\begin{tikzpicture}[baseline=(current bounding box.center),line width=.85pt,line cap=round,line join=round]
  \draw (-.40,-.48)--(0,-.20)--(.40,-.48);
  \draw (0,-.20)--(0,.15);
  \draw (0,.15) .. controls (-.24,.23) and (-.47,.40) .. (-.47,.65)
                .. controls (-.47,.90) and (-.25,1.05) .. (0,1.05)
                .. controls (.25,1.05) and (.47,.90) .. (.47,.65)
                .. controls (.47,.40) and (.24,.23) .. (0,.15);
\end{tikzpicture}=0.
\]
\noindent In the diagram for $L=(Y^*\otimes1_X)\circ(1_X\otimes Y)$ above,
$Y$ splits the right input. Its left output joins the original left input at $Y^*$.
The short edge between the vertices is the \emph{rung}. In the terminology of \cite[\S5]{AJ}, the two-strand diagram with a single rung is the \emph{essential part} of $A$. With the orientation used here, its evaluation in the tensor category is $L$. In the diagram for $A^r$ this middle piece occurs $r$ times, so its repeated composition evaluates to $L^r$ (Figure~\ref{fig:vines}).

Since $Y$ is an isometry, both $1_X\otimes Y$ and $Y\otimes1_X$ are isometries. It follows that $L=(Y\otimes1_X)^*\circ(1_X\otimes Y)$ is a \emph{contraction}, meaning that its operator norm satisfies $\|L\|\leq 1$.

The unit and $X$ summands of $X^{\otimes2}$ are orthogonal. Consequently, $e\circ Y\circ Y^*=d^{-1}\eta\circ(\eta^*\circ Y\circ Y^*)=0$.

Our normalization gives $\varepsilon\circ\eta=d\,1_{\one}$ and
\begin{equation}
u^*\circ u=1_{\one},\qquad
(u^*\otimes1)\circ(1\otimes u)=d^{-1}1_X.
\label{eq:snake}
\end{equation}
The four-term relation in $\End(X^{\otimes2})$ takes the following form.




\begin{equation}
  \rungweb
  \; - \;\channelweb
  \;=\;\frac{1}{d-1}\!
     \left(\cupcapweb
                \; - \;\parallelweb\right).
  \label{eq:fourterms}
\end{equation}
In symbols, this relation reads $(Y^*\otimes1)\circ(1\otimes Y)-Y\circ Y^*=(d-1)^{-1}(\eta\circ\eta^*-1_{X^{\otimes2}})$.
For $\Hom(X,X^{\otimes3})$ we use the following ordered basis from \cite[Example~4.3, p.~17]{AJ}.
\begin{figure}[H]
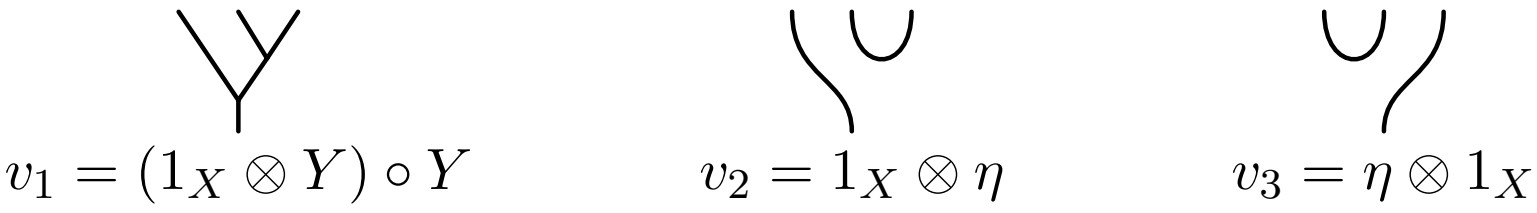

\centering
\smallskip
$\begin{array}{c@{\hspace{15mm}}c@{\hspace{15mm}}c}
 \basisone & \basistwo & \basisthree \\[3pt]
 v_1=(1_X\otimes Y)\circ Y & v_2=1_X\otimes\eta & v_3=\eta\otimes1_X
\end{array}$
\caption{The ordered basis $(v_1,v_2,v_3)$ of $\Hom(X,X^{\otimes3})$.
The normalized cup vectors are $w=v_2/\sqrt d$ and $v=v_3/\sqrt d$.}
\label{fig:AJbasis}
\end{figure}

Write $\HH$ for the completed inductive limit. At each tree level we use the inner product $\ip{b}{c}=\tr_X(c^*\circ b)$, linear in the first variable, with $\tr_X(1_X)=1$. Put $\M=\pi(F)''\subset B(\HH)$. To prove irreducibility on $H_\Om$, we first construct in $\M$ a rank-one projection on the full limit. Its translates yield the projection onto the vacuum line $\mathbb C\Om$. Jones's fixed-vector theorem for the other vacuum concerns a different cyclic representation \cite[Corollary~4.1, p.~423, and Theorem~5.2(i), p.~427]{Jones}.

\section{The local cup projection}
Fix two adjacent leaves $I,J$ of a tree. The \emph{local cup projection} $P_{IJ}$ on $\HH$ is the orthogonal projection onto the closed subspace obtained by inserting the normalized cup $u$ at $I,J$. To recover $P_{IJ}$ from the action of $F$, Lemma~\ref{lem:transfer} first uses the relations of the preceding section to show that $L^r$ converges in norm to the two-strand cup projection $e$. Lemma~\ref{lem:local} then shows that $\pi(A_{IJ})^r$ converges weakly to $P_{IJ}$, where $A_{IJ}$ (Definition~\ref{def:local-A}) fixes the other leaves pointwise and acts on $I\cup J$ as $A$ in the coordinate that maps the two halves of $[0,1]$ affinely onto $I$ and $J$, respectively. In particular, $P_{IJ}\in\M$.

\enlargethispage{1.25\baselineskip}
\begingroup
\setlength{\abovedisplayskip}{5pt plus 1pt minus 1pt}
\setlength{\belowdisplayskip}{5pt plus 1pt minus 1pt}
\begin{lemma}\label{lem:transfer}
For $d>2$, the powers of the two-strand operator $L$ satisfy
\begin{equation}
  L^r \longrightarrow e=u\circ u^* \qquad \text{in norm in } \End(X^{\otimes 2}).
  \label{eq:transfer}
\end{equation}
\end{lemma}
\begin{proof}
Put $p=Y\circ Y^*$ and $q=1_{X^{\otimes2}}-e-p$. Since $Y$ is an isometry and $e\circ p=0$, the projections $e,p,q$ are mutually orthogonal and sum to the identity.
Substituting $\eta\circ\eta^*=d\,e$ into \eqref{eq:fourterms} gives
\[
 L=p+(d-1)^{-1}(d\,e-1_{X^{\otimes2}})=e+t\,p-(d-1)^{-1}q .
\]
By orthogonality, $L^r=e+t^rp+\bigl(-(d-1)^{-1}\bigr)^rq$ for $r\geq1$. For $d>2$, both $|t|$ and $(d-1)^{-1}$ are strictly less than one, so $L^r\to e$ in norm. At $d=2$, the coefficient of $q$ is $(-1)^r$.
\end{proof}

The identity $L\circ u=u$ also follows by rotating the vertex and removing the digon. Since $u$ is an isometry and $L$ is a contraction, $\|L\|=1$. We relate this calculation to the matrix in \cite[Example~4.3, p.~17]{AJ}.
For $b:X\to X^{\otimes3}$, bend output $1$ to form a new left input. A bent
$X$-strand carries the dual object $X^*$, which we identify with $X$ by the chosen self-duality.
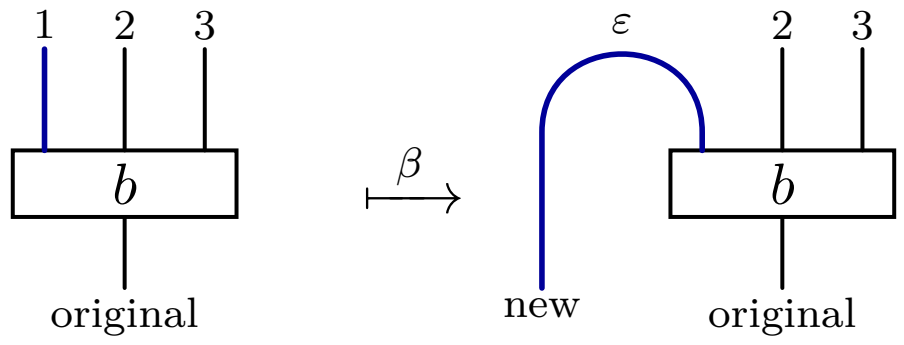
\[
\begin{tikzpicture}[x=1cm,y=1cm,line width=.75pt,line cap=round,
  leg/.style={draw=blue!60!black,line width=1.05pt},
  port/.style={font=\scriptsize,inner sep=1.5pt}]
  \foreach \origin in {0,4.35}{
    \begin{scope}[xshift=\origin cm]
      \draw (-.74,.47) rectangle (.74,.91);
      \node at (0,.69) {$b$};
      \draw (0,.47)--(0,0) node[port,below] {original};
      \foreach \x/\n in {0/2,.53/3}
        \draw (\x,.91)--(\x,1.58) node[port,above] {$\n$};
    \end{scope}}
  \draw[leg] (-.53,.91)--(-.53,1.58) node[port,above] {$1$};
  \node at (1.91,.73) {$\xmapsto{\ \beta\ }$};
  \begin{scope}[xshift=4.35cm]
    \draw[leg] (-.53,.91)--(-.53,1.03)
        .. controls (-.53,1.72) and (-1.59,1.72) .. (-1.59,1.03)
        --(-1.59,0) node[port,below] {new};
    \node[port] at (-1.06,1.75) {$\varepsilon$};
  \end{scope}
\end{tikzpicture}
\]
The cap $\varepsilon=\eta^*$ thus gives $\beta:\Hom(X,X^{\otimes3})\to\End(X^{\otimes2})$.
The cup $\eta$ bends the new input back to an output, giving the inverse.
\begin{align*}
&\beta(b)=(\varepsilon\otimes1_{X^{\otimes2}})\circ(1_X\otimes b),\qquad b\in\Hom(X,X^{\otimes3}),\\
&\beta^{-1}(f)=(1_X\otimes f)\circ(\eta\otimes1_X),\qquad f\in\End(X^{\otimes2}).
\end{align*}
The blue strand straightens on the first output of $b$ and on the first input of $f$, respectively.
\par\smallskip\begingroup\centering
\tikzset{
  snake proof/.style={x=.88cm,y=.94cm,line width=.7pt,line cap=round},
  bent strand/.style={draw=blue!60!black,line width=1.05pt},
  pics/double bend/.style={code={
    \draw[bent strand] (0,.17)--(0,.52)
      .. controls (0,.96) and (-.48,.96) .. (-.48,.52)
      --(-.48,-.48)
      .. controls (-.48,-.94) and (-.96,-.94) .. (-.96,-.48)
      --(-.96,1.05);}},
  pics/b box/.style={code={
    \draw (-.15,-.17) rectangle (1.05,.17);
    \node at (.45,0) {$b$};
    \draw (.45,-1.05)--(.45,-.17) (.45,.17)--(.45,1.05) (.9,.17)--(.9,1.05);}},
  pics/f box/.style={code={
    \draw (-.15,-.17) rectangle (1.05,.17);
    \node at (.45,0) {$f$};
    \draw (.9,-1.05)--(.9,-.17) (0,.17)--(0,1.05) (.9,.17)--(.9,1.05);}}}
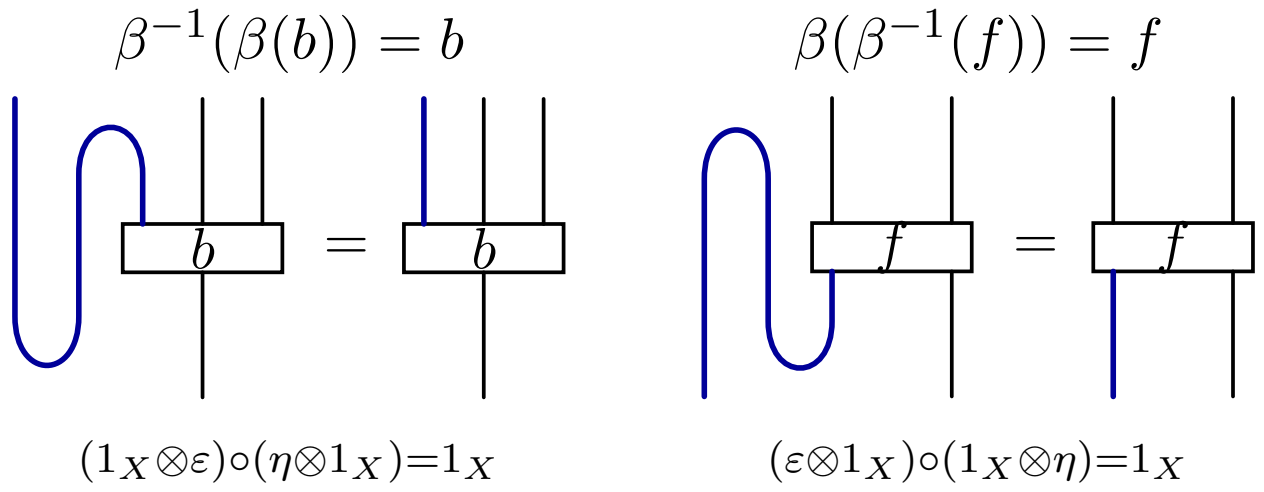
\begin{tabular}{c@{\hspace{9mm}}c}
\(\beta^{-1}(\beta(b))=b\) & \(\beta(\beta^{-1}(f))=f\)\\[3pt]
\begin{tikzpicture}[snake proof]
  \pic {b box}; \pic {double bend};
  \node at (1.53,0) {$=$};
  \begin{scope}[xshift=1.86cm]
    \pic {b box}; \draw[bent strand] (0,.17)--(0,1.05);
  \end{scope}
\end{tikzpicture}
&
\begin{tikzpicture}[snake proof]
  \pic {f box}; \pic[yscale=-1] {double bend};
  \node at (1.53,0) {$=$};
  \begin{scope}[xshift=1.86cm]
    \pic {f box}; \draw[bent strand] (0,-1.05)--(0,-.17);
  \end{scope}
\end{tikzpicture}\\
\(\scriptstyle (1_X\otimes\varepsilon)\circ(\eta\otimes1_X)=1_X\) &
\(\scriptstyle (\varepsilon\otimes1_X)\circ(1_X\otimes\eta)=1_X\)
\end{tabular}
\par\endgroup\smallskip
The two snake identities therefore give a two-sided inverse for $\beta$.
Since $L$ acts on outputs $2,3$, we have $\beta((1_X\otimes L)\circ b)=L\circ\beta(b)$.
Applying $\beta$ to each of the three diagrams $v_1,v_2,v_3$ in Figure~\ref{fig:AJbasis} gives
$(\beta(v_1),\beta(v_2),\beta(v_3))=(Y\circ Y^*,\eta\circ\eta^*,1_{X^{\otimes2}})$.
The matrix of left multiplication by $L$, in the ordered basis $(Y\circ Y^*,\eta\circ\eta^*,1_{X^{\otimes2}})$ of $\End(X^{\otimes2})$, is
\[
\begin{pmatrix}
t&0&1\\ 0&1&(d-1)^{-1}\\ 0&0&-(d-1)^{-1}
\end{pmatrix},
\qquad t=\frac{d-2}{d-1}.
\]
The third column is \eqref{eq:fourterms} solved for $L$. The three diagonal entries $t$, $1$, and $-(d-1)^{-1}$ are the coefficients of $p$, $e$, and $q$, respectively, in the decomposition of $L$ above.

The tree pairs for the powers of $A$ were used in
\cite[Example~4.1]{AJ} to determine the spectral measure of $\pi(A)$
at the vacuum vector. Here the same diagrams show how $r$ copies of
the essential part of $A$ give rise to $L^r$. Figure~\ref{fig:vines}
shows the reduced tree pairs for $A$ and $A^4$. For each $r\geq 1$,
$A^r$ acts on binary addresses by the following prefix substitutions,
leaving the suffix unchanged.
\[
0\mapsto0^{r+1},\qquad 1^i0\mapsto 0^{r+1-i}1\ \ (1\le i\le r),\qquad 1^{r+1}\mapsto1 .
\]
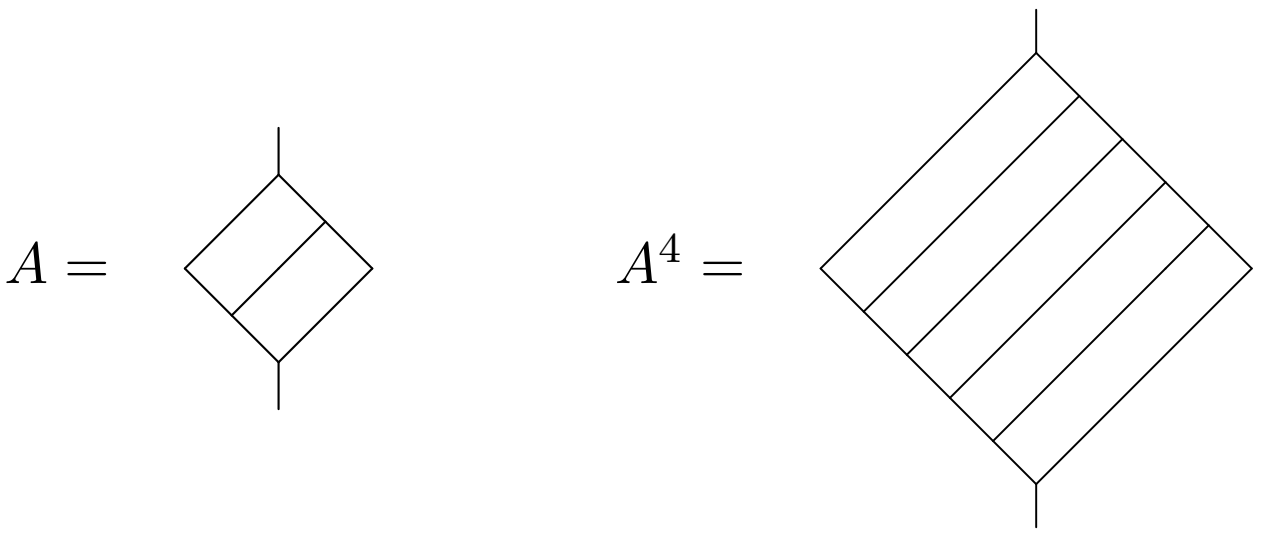
\begin{figure}[H]
\centering
\begin{tabular}{c@{\hspace{7mm}}c}
\(A=\quad\vcenter{\hbox{\begin{tikzpicture}[scale=0.62, line cap=round]
  \draw (1.5,0.5) -- (1,0);
  \draw (1.5,0.5) -- (2,0);
  \draw (1,1) -- (0,0);
  \draw (1,1) -- (1.5,0.5);
  \draw (0.5,-0.5) -- (0,0);
  \draw (0.5,-0.5) -- (1,0);
  \draw (1,-1) -- (0.5,-0.5);
  \draw (1,-1) -- (2,0);
  \draw (1,1) -- ++(0,0.5);
  \draw (1,-1) -- ++(0,-0.5);
\end{tikzpicture}}}\) &
\qquad \(A^4=\quad\vcenter{\hbox{\scalebox{.92}{\begin{tikzpicture}[scale=0.62, line cap=round]
  \draw (4.5,0.5) -- (4,0);
  \draw (4.5,0.5) -- (5,0);
  \draw (4,1) -- (3,0);
  \draw (4,1) -- (4.5,0.5);
  \draw (3.5,1.5) -- (2,0);
  \draw (3.5,1.5) -- (4,1);
  \draw (3,2) -- (1,0);
  \draw (3,2) -- (3.5,1.5);
  \draw (2.5,2.5) -- (0,0);
  \draw (2.5,2.5) -- (3,2);
  \draw (0.5,-0.5) -- (0,0);
  \draw (0.5,-0.5) -- (1,0);
  \draw (1,-1) -- (0.5,-0.5);
  \draw (1,-1) -- (2,0);
  \draw (1.5,-1.5) -- (1,-1);
  \draw (1.5,-1.5) -- (3,0);
  \draw (2,-2) -- (1.5,-1.5);
  \draw (2,-2) -- (4,0);
  \draw (2.5,-2.5) -- (2,-2);
  \draw (2.5,-2.5) -- (5,0);
  \draw (2.5,2.5) -- ++(0,0.5);
  \draw (2.5,-2.5) -- ++(0,-0.5);
\end{tikzpicture}}}}\)
\end{tabular}
\caption{Reduced tree pairs with the domain tree above and the range tree below, glued at corresponding leaves in left-to-right order.}
\label{fig:vines}
\end{figure}

Cut at the two half-intervals. In the domain forest, splitting the rightmost leaf at each of the $r$ steps produces a tree called the \emph{right vine}. The range forest contains its mirror image, the \emph{left vine}, obtained by splitting the leftmost leaf at each step. In their contraction, each right split pairs with a left merge. Interchanging operations on disjoint strands exhibits $r$ successive copies of the single-rung diagram, the \emph{essential part} of $A$ in the terminology of \cite[\S5, p.~23]{AJ}. Each copy evaluates to $L$, so the middle part of the diagram evaluates to $L^r$.
\endgroup

\begin{definition}\label{def:local-A}
Let $I$ and $J$ be consecutive leaves of a finite binary tree $t$, with $I$ to the left of $J$. Write $t_I$ and $t_J$ for the trees obtained from $t$ by splitting $I$ and $J$, respectively. Define
\[
 A_{IJ}:=t_I/t_J\in F .
\]
Thus $t_J$ is the domain tree and $t_I$ is the range tree. The element $A_{IJ}$ fixes the complement of $I\cup J$ pointwise.
\end{definition}

Fix $t$ and its two consecutive leaves $I,J$. Let $s$ be any tree obtained from $t$
by refining only the leaves outside $I,J$. Each leaf contributes one copy of $X$.
If $s$ has $\ell$ leaves to the left of $I$ and $m$ to the right of $J$,
write $B=X^{\otimes\ell}$ and $C=X^{\otimes m}$, taking $X^{\otimes0}=\one$.
For five leaves with $I,J$ in positions three and four, this gives
\[
\underbrace{X\otimes X}_{B}\ \otimes\
\underbrace{X}_{I}\ \otimes\ \underbrace{X}_{J}\ \otimes\
\underbrace{X}_{C}.
\]
At the tree $s$, the exterior space is $\Hom(X,B\otimes C)$. Splitting an exterior
leaf applies $Y$ to its factor in $B$ or $C$. The completed inductive limit of
these spaces under the exterior refinements is denoted by $\mathcal D$.

A vector at level $s$ of the exterior system is represented by a morphism
$f\in\Hom(X,B\otimes C)$. The tree $s$ includes the leaves $I$ and $J$,
and the outputs of $f$ are indexed by the exterior leaves alone. We write
$[s,f]_{\mathcal D}$ for the equivalence class of the pair $(s,f)$ under
exterior refinements.
Define the cup insertion map $J_u:\mathcal D\to\HH$ on these representatives by
\begin{equation}\label{eq:cup-insertion}
 J_u[s,f]_{\mathcal D}
   =\bigl[s,\,(1_B\otimes u\otimes 1_C)\circ f\bigr]_{\HH}.
\end{equation}
Both representatives use the same tree $s$. In the first, the outputs of $f$
correspond to the exterior leaves. In the second, the two additional outputs
supplied by $u$ correspond to $I$ and $J$.
In the diagram below, each outer strand represents the indicated tensor product.
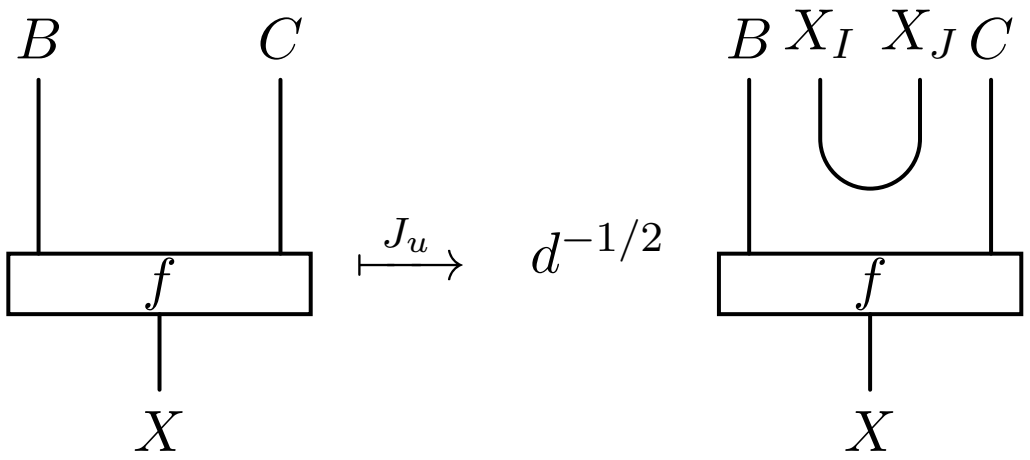
\[
\begin{tikzpicture}[line width=.75pt,line cap=round]
  \foreach \offset in {0,4.7}{
    \begin{scope}[xshift=\offset cm]
      \draw (0,-.7) node[below] {$X$} -- (0,-.2);
      \draw (-1,-.2) rectangle (1,.2);
      \node at (0,0) {$f$};
      \draw (-.8,.2) -- (-.8,1.35) node[above] {$B$};
      \draw (.8,.2) -- (.8,1.35) node[above] {$C$};
    \end{scope}}
  \node at (1.66,.25) {$\xmapsto{\;J_u\;}$};
  \node at (2.90,.25) {$d^{-1/2}$};
  \begin{scope}[xshift=4.7cm]
    \draw (-.33,1.35) node[above] {$X_I$} -- (-.33,.96)
      arc[start angle=180,end angle=360,radius=.33] -- (.33,1.35) node[above] {$X_J$};
  \end{scope}
\end{tikzpicture}
\]
Here $X_I$ and $X_J$ label the two copies of $X$ inserted at $I$ and $J$.
Insertion preserves norms since $u^*\circ u=1$, and it commutes with every exterior refinement.
\begin{lemma}\label{lem:local}
Assume $d>2$. Let $t$ be a finite binary tree with $n\geq 2$ leaves, numbered from left to right. Fix $1\leq i<n$, and let $I$ and $J$ be the dyadic intervals corresponding to leaves $i$ and $i+1$, respectively. Let $A_{IJ}=t_I/t_J$ be as in Definition~\ref{def:local-A}.

Set $U=\pi(A_{IJ})$, and let $J_u$ be the isometry that inserts the normalized cup $u$ at $I,J$. Then
\[
 U^r\xrightarrow[r\to\infty]{\mathrm{WOT}} P_{IJ}:=J_uJ_u^*\in\M .
\]
For every $b\in\Hom(X,X^{\otimes n})$, the action of this projection on the vector $[t,b]$ is given by
\[
 P_{IJ}[t,b]
 =\bigl[t,\,(1_X^{\otimes(i-1)}\otimes e\otimes1_X^{\otimes(n-i-1)})\circ b\bigr],
 \qquad e=u\circ u^* .
\]
The same formula holds at any tree having $I$ and $J$ as leaves, with $i$ the position of $I$ and $n$ the number of leaves of that tree.
\end{lemma}
\begin{proof}
We begin by showing that $UJ_u=J_u$.
Take a finite-level vector $\xi=[s,f]_{\mathcal D}$ with $f:X\to B\otimes C$. Splitting $I$ or $J$ in $s$ gives trees $s_I$ and $s_J$. The pair $s_I/s_J$ represents $A_{IJ}$ because $s$ refines $t$ only at exterior leaves.
At the domain tree $s_J$, we split the right output of the cup in \eqref{eq:cup-insertion}, so $J_u\xi$ is represented by
\[
  (1_B\otimes ((1\otimes Y)\circ u)\otimes 1_C)\circ f.
\]
The action of $U$ carries this same morphism to the range tree $s_I$. To represent $J_u\xi$ at $s_I$, we split the left output of the cup, obtaining
\[
  (1_B\otimes ((Y\otimes 1)\circ u)\otimes 1_C)\circ f.
\]
The diagram below shows the two refinements of the cup. The common factor $d^{-1/2}$ is omitted.
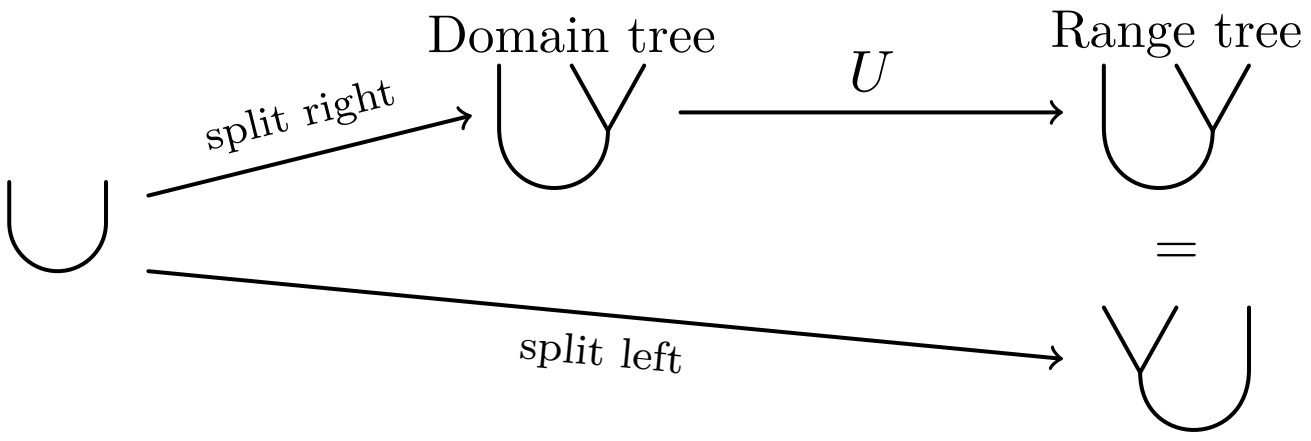
\[
\begin{tikzpicture}[line width=.75pt,line cap=round,line join=round,
  pics/right split/.style={code={
    \draw (-.48,.46)--(-.48,.05) .. controls (-.48,-.48) and (.24,-.48) .. (.24,.03);
    \draw (.24,.03)--(0,.46) (.24,.03)--(.48,.46);}}]
  \node[font=\small] at (3.4,1.35) {Domain tree};
  \node[font=\small] at (7.4,1.35) {Range tree};
  \draw (-.32,.37)--(-.32,.10) arc[start angle=180,end angle=360,radius=.32]--(.32,.37);
  \draw[->] (.60,.28)--(2.74,.81) node[midway,above,sloped,font=\scriptsize]{split right};
  \pic at (3.4,.68) {right split};
  \draw[->] (4.12,.83)--(6.65,.83) node[midway,above] {$U$};
  \pic at (7.4,.68) {right split};
  \draw[->] (.60,-.22)--(6.65,-.80) node[midway,below,sloped,font=\scriptsize]{split left};
  \pic[xscale=-1] at (7.4,-.92) {right split};
  \node at (7.4,-.10) {$=$};
\end{tikzpicture}
\]
Rotational invariance gives $(1\otimes Y)\circ u=(Y\otimes 1)\circ u$, so the two representatives at the range tree coincide. Thus $UJ_u\xi=J_u\xi$ for every finite-level $\xi$, and by density $UJ_u=J_u$ on $\mathcal D$.

Put $P=J_uJ_u^*$. Since $UJ_u=J_u$, we have $UP=P$. Multiplying by $U^*$ gives $U^*P=P$, and taking adjoints gives $PU=P$. Thus $U$ fixes the range of $P$ pointwise. It remains to show that $\ip{U^k\xi}{\zeta}-\ip{P\xi}{\zeta}\to0$ for finite-level vectors $\xi,\zeta$.

Fix an exterior refinement with $I,J$ as leaves. From this tree form $T_s$ by attaching a tree $s$ with $m$ leaves at $I$, and $T_h$ by attaching a tree $h$ with $n$ leaves at $J$. Choose any morphisms $z$ at $T_s$ and $w$ at $T_h$. They specify the vectors $x=[T_s,z]$ and $y=[T_h,w]$ in the notation of Section~1. We consider these pairs first because the two refinements are on different leaves. Suppressing the identity maps on $B,C$, set
\[
 b=(Y_s^*\otimes1_X)\circ z,\qquad c=(1_X\otimes Y_h^*)\circ w .
\]
In $b$, the map $Y_s^*:X^{\otimes m}\to X$ takes the $m$ outputs of $z$ over $I$ to one, and $z$ already has one output over $J$. In $c$, $w$ already has one output over $I$, and $Y_h^*:X^{\otimes n}\to X$ takes its $n$ outputs over $J$ to one. Thus $b,c:X\to B\otimes X\otimes X\otimes C$.

Attaching $h$ at $J$ in $T_s$ gives the same tree as attaching $s$ at $I$ in $T_h$. The dashed line in the first diagram marks this common refinement. Between $z$ and $w^*$ we show only the strands over $I$ (left) and $J$ (right).
\begingroup
\newcommand{\refinementdiagram}[2]{\vcenter{\hbox{%
  \begin{tikzpicture}[x=1cm,y=1cm,line width=.65pt,line cap=round,
                     line join=round,font=\small]
    \draw (0,-1.34)--(0,-1.17) (0,1.17)--(0,1.34);
    \draw (-1.12,-1.17) rectangle (1.12,-.83);
    \draw (-1.12,.83) rectangle (1.12,1.17);
    \node at (0,-1) {$z$};
    \node at (0,1) {$w^*$};
    \begin{scope}[shift={(-.62,#1)}]
      \draw (-.46,-.20)--(.46,-.20)--(.28,.20)--(-.28,.20)--cycle;
      \node[font=\footnotesize] at (0,0) {$Y_s^*$};
    \end{scope}
    \foreach \x in {-.95,-.29} {\draw (\x,-.83)--(\x,{#1-.20});}
    \node at (-.62,{(-.83+#1-.20)/2}) {$\cdots$};
    \draw (-.62,{#1+.20})--(-.62,.83);
    \begin{scope}[shift={(.62,#2)}]
      \draw (-.28,-.20)--(.28,-.20)--(.46,.20)--(-.46,.20)--cycle;
      \node[font=\footnotesize] at (0,0) {$Y_h$};
    \end{scope}
    \draw (.62,-.83)--(.62,{#2-.20});
    \foreach \x in {.29,.95} {\draw (\x,{#2+.20})--(\x,.83);}
    \node at (.62,{(.83+#2+.20)/2}) {$\cdots$};
    \draw[gray,densely dashed,thin] (-1.16,0)--(1.16,0);
  \end{tikzpicture}}}}
\begin{align*}
  \ip{x}{y}
  &= \ip{(1_{X^{\otimes m}}\otimes Y_h)\circ z}
         {(Y_s\otimes 1_{X^{\otimes n}})\circ w}\\
  &= \tr_X\!\left(\refinementdiagram{.39}{-.39}\right)
   = \tr_X\!\left(\refinementdiagram{-.39}{.39}\right)\\
  &= \ip{(Y_s^*\otimes 1_X)\circ z}{(1_X\otimes Y_h^*)\circ w}
   = \ip{b}{c}.
\end{align*}
\endgroup
Since $Y_s^*$ acts over $I$ and $Y_h$ over $J$, we can slide $Y_s^*$ down and $Y_h$ up. In the second diagram the morphism below the dashed line is $b=(Y_s^*\otimes 1_X)\circ z$, and the morphism above it is $c^*=w^*\circ(1_X\otimes Y_h)$.

To apply $U$ to $x$, split the output of $z$ over $J$ by $Y$. The action carries the resulting morphism $z'=(1_{X^{\otimes m}}\otimes Y)\circ z$ to the range tree. There $J$ is a single leaf, and the subtree $s'$ over $I$ consists of a caret with $s$ attached to its left child. Thus $Y_{s'}=(Y_s\otimes1_X)\circ Y$. Define $b'$ from $Ux$ in the same way as $b$ from $x$. Then
\begin{align*}
 b' &= (Y_{s'}^*\otimes1_X)\circ z'\\
    &= (Y^*\otimes1_X)\circ(Y_s^*\otimes1_{X^{\otimes2}})
       \circ(1_{X^{\otimes m}}\otimes Y)\circ z\\
    &= (Y^*\otimes1_X)\circ(1_X\otimes Y)\circ(Y_s^*\otimes1_X)\circ z\\
    &= (Y^*\otimes1_X)\circ(1_X\otimes Y)\circ b=L\circ b.
\end{align*}
The third line uses the fact that $Y_s^*$ acts on the $m$ outputs of $z$ over $I$ and $Y$ on its single output over $J$, so either order gives $Y_s^*\otimes Y$. The last line uses the definitions of $b$ and $L$. Since $J$ is again a single leaf, the same calculation applies at each step. Let $b^{(r)}$ be the morphism obtained from the representative of $U^r x$ by applying the adjoint of the tree morphism over $I$, just as for $b$ and $b'$. Then $b^{(0)}=b$ and $b^{(r+1)}=L\circ b^{(r)}$. Hence $b^{(r)}=L^r\circ b$ and $\ip{U^r x}{y}=\ip{L^r\circ b}{c}$, as illustrated in Figure~\ref{fig:three-rungs}.

\begin{figure}[H]
\centering
\begin{minipage}{.18\linewidth}\centering
\begin{tikzpicture}[x=1cm,y=0.46cm,line width=.65pt]
\draw (0,0)--(0,2.4) (1.1,0)--(1.1,2.4);
\foreach \y in {0.5,1.2,1.9}{\draw (0,\y+.16)--(1.1,\y-.16);}
\draw (-.27,-.55) rectangle (1.37,0);
\draw (-.27,2.4) rectangle (1.37,2.95);
\node at (.55,-.275) {$b$}; \node at (.55,2.675) {$c^*$};
\end{tikzpicture}
\end{minipage}\hfill
\begin{minipage}{.79\linewidth}
\caption{The coefficient $\ip{U^3x}{y}=\ip{L^3\circ b}{c}$. Read from bottom to top, the three rungs are the three copies of $L$ between $b$ and $c^*$. Only the two outputs over $I,J$ are shown.}
\label{fig:three-rungs}
\end{minipage}
\end{figure}
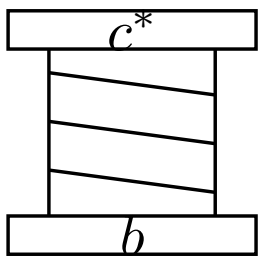

To compute the coefficient of $P$, take a finite-level vector $\alpha\in\mathcal D$ represented by $f$ at a common exterior refinement. At this level put $\iota=1_B\otimes u\otimes1_C$. By \eqref{eq:cup-insertion},
\[
 \ip{x}{J_u\alpha}=\ip{b}{\iota\circ f}=\ip{\iota^*\circ b}{f}.
\]
Thus $J_u^*x$ and $J_u^*y$ are represented by $\iota^*\circ b$ and $\iota^*\circ c$, respectively. When $I,J$ are single leaves, $P$ therefore acts at that level by left composition with $\iota\circ\iota^*=1_B\otimes e\otimes1_C$. In particular,
\[
 \ip{Px}{y}=\ip{\iota^*\circ b}{\iota^*\circ c}
           =\ip{(1_B\otimes e\otimes1_C)\circ b}{c}.
\]
Suppressing the exterior identity maps again and subtracting the two coefficients gives
\begin{equation}
 \ip{U^r x}{y}-\ip{Px}{y}=\ip{(L^r-e)\circ b}{c}\longrightarrow0
 \label{eq:cuts}
\end{equation}
by Lemma~\ref{lem:transfer}.

Finally, let $\xi,\zeta$ be arbitrary finite-level vectors and pass to a common exterior refinement. Use the coordinate that maps $[0,1/2]$ affinely onto $I$ and $[1/2,1]$ affinely onto $J$. In this coordinate $A^p(x)\to0$ for every $0<x<1$. The chosen representative of $\xi$ has only finitely many partition points in the interior of $I\cup J$. Choose $p$ so that $A^p$ carries all their coordinates into $(0,1/2)$. The extra cuts needed to apply $A^p$ are carried to cuts of its range tree, which leaves the right half unsplit. Thus $x=U^p\xi$ has a representative refined only on $I$ within the pair. By reflection one can choose $q$ so that $y=U^{-q}\zeta$ is refined only on $J$. For $k=p+r+q$, unitarity and $UP=PU=P$ give
\[
 \ip{U^k\xi}{\zeta}-\ip{P\xi}{\zeta}
 =\ip{U^r x}{y}-\ip{Px}{y}\longrightarrow0
\]
by \eqref{eq:cuts}. Since finite-level vectors are dense and $\|U^k\|=1$, this proves weak convergence on $\HH$. The weak limit $P$ belongs to $\M$.
\end{proof}

\section{Irreducibility and unitary equivalence}
To prove irreducibility, we apply Lemma~\ref{lem:local} to the first two and the last two leaves of the same three-leaf tree. If $P$ and $Q$ are the corresponding cup projections, Lemma~\ref{lem:overlap} shows that $QPQ$ has rank one on the full inductive limit. We then use this operator to obtain the projection onto the vacuum line $\mathbb C\Om$.

\begin{figure}[h]
\centering
\begin{tabular}{c@{\hspace{22mm}}c}
\(A_{12}=\quad\vcenter{\hbox{\begin{tikzpicture}[scale=0.7, line cap=round]
  \draw (1.5,0.5) -- (1,0);
  \draw (1.5,0.5) -- (2,0);
  \draw (1,1) -- (0,0);
  \draw (1,1) -- (1.5,0.5);
  \draw (1.5,1.5) -- (1,1);
  \draw (1.5,1.5) -- (3,0);
  \draw (0.5,-0.5) -- (0,0);
  \draw (0.5,-0.5) -- (1,0);
  \draw (1,-1) -- (0.5,-0.5);
  \draw (1,-1) -- (2,0);
  \draw (1.5,-1.5) -- (1,-1);
  \draw (1.5,-1.5) -- (3,0);
  \draw (1.5,1.5) -- ++(0,0.5);
  \draw (1.5,-1.5) -- ++(0,-0.5);
\end{tikzpicture}}}\) &
\(A_{23}=\quad\vcenter{\hbox{\begin{tikzpicture}[scale=0.7, line cap=round]
  \draw (0.5,0.5) -- (0,0);
  \draw (0.5,0.5) -- (1,0);
  \draw (2.5,0.5) -- (2,0);
  \draw (2.5,0.5) -- (3,0);
  \draw (1.5,1.5) -- (0.5,0.5);
  \draw (1.5,1.5) -- (2.5,0.5);
  \draw (1.5,-0.5) -- (1,0);
  \draw (1.5,-0.5) -- (2,0);
  \draw (1,-1) -- (0,0);
  \draw (1,-1) -- (1.5,-0.5);
  \draw (1.5,-1.5) -- (1,-1);
  \draw (1.5,-1.5) -- (3,0);
  \draw (1.5,1.5) -- ++(0,0.5);
  \draw (1.5,-1.5) -- ++(0,-0.5);
\end{tikzpicture}}}\)
\end{tabular}
\caption{The action of the element on the left fixes $1$ pointwise and is supported on $0$. The action of the element on the right fixes $00$ pointwise and is supported on $01\cup1$ (here an address denotes its dyadic interval).}
\label{fig:local}
\end{figure}
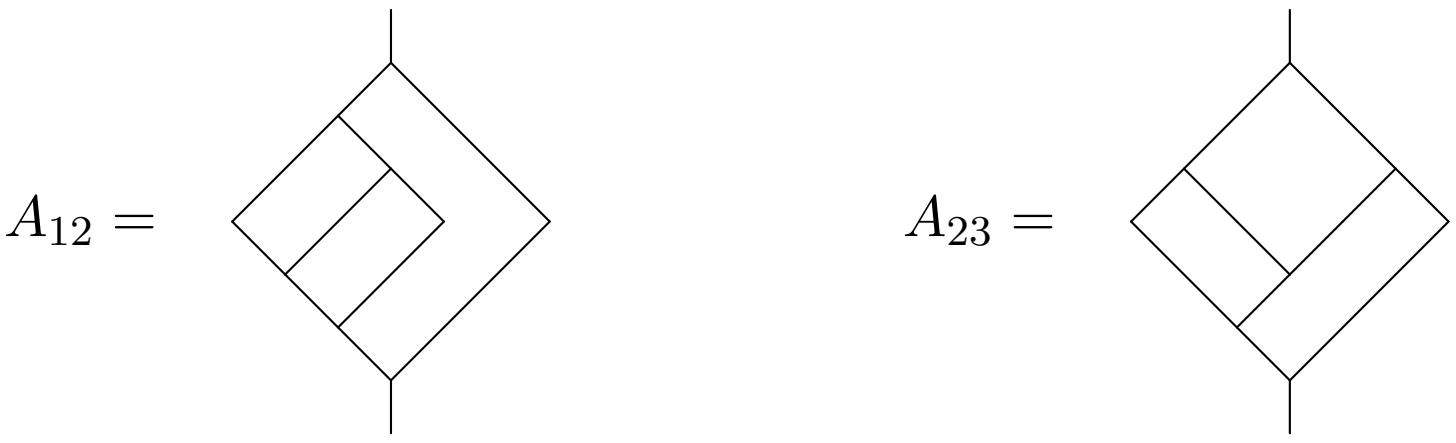

Bisect $[0,1]$ and then bisect its left half. Number the resulting leaf intervals from left to right:
\[
 I_1=[0,1/4]\leftrightarrow (00),\qquad I_2=[1/4,1/2]\leftrightarrow (01),\qquad I_3=[1/2,1]\leftrightarrow(1).
\]
Here the binary addresses in parentheses record left ($0$) and right ($1$) turns from the root. Write $P_{ij}:=P_{I_i I_j}$ for the cup projection of Lemma~\ref{lem:local} on two adjacent leaves. Let $P,Q$ denote the two projections and $v,w$ the vectors represented at this partition by the following morphisms.
\begin{equation}\label{eq:three-leaf-notation}
\begin{aligned}
 P&:=P_{12}, &\qquad v&:=u\otimes1_X,\\
 Q&:=P_{23}, & w&:=1_X\otimes u.
\end{aligned}
\end{equation}
At this three-leaf level, $P$ acts by $e\otimes 1_X$ and $Q$ by $1_X\otimes e$, so their pairs of leaves overlap at $I_2$. Figure~\ref{fig:local} shows the tree pairs for $A_{I_1I_2}$ and
$A_{I_2I_3}$ relative to the same three-leaf partition.

\begin{lemma}\label{lem:overlap}
With the notation of \eqref{eq:three-leaf-notation}, the following identity holds on the full inductive limit $\HH$.
\begin{equation}
  QPQ=d^{-2}\ketproj{w}.
  \label{eq:rankone}
\end{equation}
In particular, the orthogonal projection onto $\mathbb Cw$ belongs to $\M$.
\end{lemma}
\begin{proof}
Let $\tau$ be the tree with leaf addresses $00,01,1$, and write
$\mathcal D_{ij}$ for the exterior space of the pair $I_i,I_j$.
For $I_1,I_2$ the only exterior leaf is $I_3$, and for $I_2,I_3$ it is $I_1$.
Take finite-level vectors $\xi=[s,a]$ and $\zeta=[h,b]$ in $\HH$. If $s$ and $h$
have $m$ and $n$ leaves, respectively, then $a\in\Hom(X,X^{\otimes m})$ and
$b\in\Hom(X,X^{\otimes n})$. The corresponding exterior refinements of $\tau$ are
\[
 t_{12}=(1\otimes1\otimes s)\circ\tau,\qquad
 t_{23}=(h\otimes1\otimes1)\circ\tau.
\]
Define $J_{12},J_{23}:\HH\to\HH$ as the compositions shown in the two rows below.
\[
\begin{aligned}
 [s,a]_{\HH}&\longmapsto [t_{12},a]_{\mathcal D_{12}}
              \xmapsto{\;J_u\;} [t_{12},u\otimes a]_{\HH},\\
 [h,b]_{\HH}&\longmapsto [t_{23},b]_{\mathcal D_{23}}
              \xmapsto{\;J_u\;} [t_{23},b\otimes u]_{\HH}.
\end{aligned}
\]
The first arrow identifies $\HH$ unitarily with $\mathcal D_{ij}$.
Indeed, every exterior refinement is uniquely determined by the tree on the
single exterior leaf. Refining that tree applies the same maps to the morphism
and gives the same level inner products as in $\HH$. The second arrow is
the cup insertion \eqref{eq:cup-insertion} for the indicated pair.
Thus Lemma~\ref{lem:local} gives
\[
P=J_{12}J_{12}^*,\quad Q=J_{23}J_{23}^*,\quad
J_{12}\Om=v,\quad J_{23}\Om=w .
\]

For the second arrow in the first row, take $B=\one$, $C=X^{\otimes m}$ and
$f=a$ in \eqref{eq:cup-insertion}. The identity $1_{\one}$ is represented by the empty diagram.
The dashed line in the first diagram marks the level of composition.
\begingroup
\newcommand{\cupandbox}[2]{\vcenter{\hbox{%
  \begin{tikzpicture}[x=.74cm,y=.61cm,line width=.75pt,line cap=round,
                      line join=round,every node/.style={font=\small,inner sep=1pt}]
    #2
    \draw (0,2.77)--(0,2.32)
      .. controls (0,1.61) and (1.04,1.61) .. (1.04,2.32)--(1.04,2.77);
    \node at (.52,2.12) {$u$};
    \node[above] at (0,2.77) {$X$};
    \node[above] at (1.04,2.77) {$X$};
    \node[draw,minimum width=7mm,minimum height=3.8mm] (a) at (2.12,#1) {$a$};
    \draw (2.12,.08)--(a.south) (a.north)--(2.12,2.77);
    \node[above] at (2.12,2.77) {$X^{\otimes m}$};
    \node[below] at (2.12,.08) {$X$};
  \end{tikzpicture}}}}
\[
 (u\otimes1_{X^{\otimes m}})\circ a
 = (u\otimes1_{X^{\otimes m}})\circ(1_{\one}\otimes a)
 = \cupandbox{.65}{\draw[gray,dashed,thin] (-.25,1.40)--(2.48,1.40);}
 = \cupandbox{1.94}{}
 = u\otimes a .
\]
\endgroup
The first two outputs come from $u$ and the remaining $m$ from $a$. For $J_{23}\zeta$, the tree $h$ refines the first leaf and the cup occupies the last two, giving $(1_{X^{\otimes n}}\otimes u)\circ b=b\otimes u$.

Both trees refine to $r=(h\otimes1\otimes s)\circ\tau$. With $v=u\otimes1_X$ and $w=1_X\otimes u$, the corresponding pairs are
\begin{align*}
 J_{12}\xi=J_{12}[s,a]
 &=\bigl[(1\otimes1\otimes s)\circ\tau,\;u\otimes a\bigr]\\
 &=\bigl[r,\;\bigl((Y_h\otimes1_X)\circ u\bigr)\otimes a\bigr]\\
 &=\bigl[r,\;(Y_h\otimes1_X\otimes a)\circ v\bigr],\\[4pt]
 J_{23}\zeta=J_{23}[h,b]
 &=\bigl[(h\otimes1\otimes1)\circ\tau,\;b\otimes u\bigr]\\
 &=\bigl[r,\;b\otimes\bigl((1_X\otimes Y_s)\circ u\bigr)\bigr]\\
 &=\bigl[r,\;(b\otimes1_X\otimes Y_s)\circ w\bigr].
\end{align*}
Taking the inner product at $r$ gives
\begin{align*}
 \ip{J_{12}\xi}{J_{23}\zeta}
 &=\bigl\langle (Y_h\otimes1_X\otimes a)\circ v,\,
                  (b\otimes1_X\otimes Y_s)\circ w\bigr\rangle\\
 &=\tr_X\!\left(w^*\circ
    \bigl((b^*\circ Y_h)\otimes 1_X\otimes(Y_s^*\circ a)\bigr)\circ v\right).
\end{align*}
The two outer factors belong to $\End(X)=\mathbb C1_X$. Since $\tr_X(1_X)=1$, their scalar coefficients are their normalized traces. Using $\Om=[h,Y_h]=[s,Y_s]$, we obtain
\begin{align*}
 \ip{\Om}{\zeta}
 &=\ip{[h,Y_h]}{[h,b]}=\ip{Y_h}{b}=\tr_X(b^*\circ Y_h),\\
 \ip{\xi}{\Om}
 &=\ip{[s,a]}{[s,Y_s]}=\ip{a}{Y_s}=\tr_X(Y_s^*\circ a).
\end{align*}
Thus $b^*\circ Y_h=\ip{\Om}{\zeta}1_X$ on $I_1$ and $Y_s^*\circ a=\ip{\xi}{\Om}1_X$ on $I_3$. In the first diagram, $v$ gives the cup on the lower left and $w^*$ the cap on the upper right. Taking the two scalars outside the trace gives
\begingroup
\newcommand{\overlapstrand}[1]{\vcenter{\hbox{%
  \begin{tikzpicture}[x=.84cm,y=.80cm,line width=.75pt,line cap=round,
                     line join=round,every node/.style={font=\small,inner sep=2pt}]
    \draw (2.6,-1.03)--(2.6,.38)
      .. controls (2.6,1.01) and (1.3,1.01) .. (1.3,.38)
      --(1.3,-.38)
      .. controls (1.3,-1.01) and (0,-1.01) .. (0,-.38)
      --(0,1.03);
    \node at (.65,-.48) {$u$};
    \node at (1.95,.49) {$u^*$};
    #1
  \end{tikzpicture}}}}
\begin{align*}
 \ip{J_{12}\xi}{J_{23}\zeta}
 &=\tr_X\!\left(\,\overlapstrand{
       \node[draw,fill=white] at (0,0) {$b^*\circ Y_h$};
       \node[draw,fill=white] at (2.6,0) {$Y_s^*\circ a$};
     }\,\right)
  =\ip{\xi}{\Om}\ip{\Om}{\zeta}\,\tr_X\!\left(\,\overlapstrand{}\,\right)\\
 &=d^{-1}\ip{\xi}{\Om}\ip{\Om}{\zeta}.
\end{align*}
\endgroup
In the last equality the strand straightens by the adjoint of \eqref{eq:snake}. The normalized cup and cap each supply a factor $d^{-1/2}$, so $w^*\circ v=d^{-1}1_X$.
For $T=J_{23}^*J_{12}$ this gives
\[
  \ip{T\xi}{\zeta}=\ip{J_{12}\xi}{J_{23}\zeta}
  =\bigl\langle d^{-1}\ip{\xi}{\Om}\Om,\zeta\bigr\rangle .
\]
By density of the finite-level vectors, $T\xi=d^{-1}\ip{\xi}{\Om}\Om$ for every $\xi\in\HH$. Thus $T=d^{-1}P_\Om$, where $P_\Om=\ketproj{\Om}$ is the orthogonal projection onto $\mathbb C\Om$, and $TT^*=d^{-2}P_\Om$.
Expanding $P$ and $Q$ gives
\begin{align*}
 QPQ
 &=(J_{23}J_{23}^*)(J_{12}J_{12}^*)(J_{23}J_{23}^*)\\
 &=J_{23}TT^*J_{23}^*
  =d^{-2}J_{23}P_\Om J_{23}^* .
\end{align*}
Since $J_{23}\Om=w$, for every $x\in\HH$ we have
\[
 J_{23}P_\Om J_{23}^*x
 =\ip{J_{23}^*x}{\Om}\,J_{23}\Om
 =\ip{x}{w}\,w .
\]
Hence $QPQ=d^{-2}\ketproj{w}$.
As $P,Q\in\M$, also $\ketproj{w}=d^2QPQ\in\M$.
\end{proof}

We are now in a position to prove the main result of the article.

\begin{proof}[Proof of Theorem~\ref{thm:main}] \textbf{Irreducibility}.
At $d=2$, irreducibility follows from the quasi-regular realization and \cite[Corollary~2.11]{AN}, as explained in the introduction. Suppose $d>2$.
By Lemma~\ref{lem:overlap}, the projection onto $\mathbb Cw$ belongs to $\M$. We use the $F$-orbit of $w$ to obtain the projection onto $\mathbb C\Om$. For the tree $\tau$ with leaf addresses $00,01,1$, write $D:=Y_\tau=(Y\otimes1_X)\circ Y$. At $\tau$, the vector $w$ is represented by $1_X\otimes u$. Writing $w$ also for this morphism, we obtain the following identity by rotating the vertex and removing the digon.
\begin{equation}\label{eq:lastleaf}
 \begin{aligned}
 D^*\circ w &= Y^*\circ(Y^*\otimes1_X)\circ(1_X\otimes u)\\[3pt]
      &= d^{-1/2}\,\vcenter{\hbox{\scalebox{1.6}{\webpic{
           \draw (0,-.50)--(0,-.18)
             .. controls (0,-.10) and (.12,-.06) .. (.19,.035);
           \draw (.19,.035) .. controls (.29,-.035) and (.37,-.10) .. (.37,-.20)
             .. controls (.37,-.43) and (.85,-.43) .. (.85,-.20)
             -- (.85,.08) .. controls (.85,.16) and (.69,.23) .. (.54,.30);
           \draw (.19,.035) .. controls (.23,.14) and (.37,.23) .. (.54,.30)
             -- (.54,.50);
         }}}}
       \quad\overset{\text{rotation}}{=}\quad
       d^{-1/2}\,\vcenter{\hbox{\scalebox{1.6}{\digonweb}}}
       \quad\overset{\text{digon}}{=}\quad
       d^{-1/2}\,\vcenter{\hbox{\scalebox{1.6}{\strandweb}}}\\[3pt]
      &= d^{-1/2}1_X .
 \end{aligned}
\end{equation}

Fix a tree $s$ with $n$ leaves and let $P_s$ be the orthogonal projection onto the subspace of $\HH$ represented at $s$. We choose $g_s\in F$ so that $P_s\pi(g_s)w=d^{-1/2}\Om$.

Take the domain and range trees to be
\[
 T_{\mathrm{dom}}=(s\otimes 1\otimes 1)\circ\tau,\qquad
 T_{\mathrm{ran}}=(1^{\otimes(n-1)}\otimes\tau)\circ s .
\]
Both have $n+2$ leaves and define $g_s=T_{\mathrm{ran}}/T_{\mathrm{dom}}$. By the equivalence relation of Section~1,
\begin{align*}
 w=[\tau,1_X\otimes u]
   &=\big[(s\otimes 1\otimes 1)\circ\tau,\,
          (Y_s\otimes 1_X\otimes 1_X)\circ(1_X\otimes u)\big]\\
   &=[T_{\mathrm{dom}},Y_s\otimes u].
\end{align*}
Hence
\[
 w_s:=\pi(g_s)w
 =\pi(g_s)[T_{\mathrm{dom}},Y_s\otimes u]
 =[T_{\mathrm{ran}},Y_s\otimes u].
\]

For $f\in\Hom(X,X^{\otimes n})$, the same equivalence relation gives
\[
 [s,f]
 =\big[(1^{\otimes(n-1)}\otimes\tau)\circ s,\,
        (1_{X^{\otimes(n-1)}}\otimes D)\circ f\big]
 =[T_{\mathrm{ran}},V\circ f],
 \qquad V=1_{X^{\otimes(n-1)}}\otimes D .
\]
Since $u:\one\to X^{\otimes2}$, tensoring $Y_s$ with $u$ places the cup to the right of the $n$ outputs of $Y_s$. Writing $1_{X^{\otimes n}}=1_{X^{\otimes(n-1)}}\otimes 1_X$ gives
\begin{align*}
 Y_s\otimes u
 &= (1_{X^{\otimes n}}\otimes u)\circ Y_s\\
 &= \bigl(1_{X^{\otimes(n-1)}}\otimes(1_X\otimes u)\bigr)\circ Y_s\\
 &= (1_{X^{\otimes(n-1)}}\otimes w)\circ Y_s .
\end{align*}
The left strand carries the first $n-1$ outputs of $Y_s$. In the dashed box, the three inputs of $D^*$ meet the last output of $Y_s$ and the two legs of the normalized cup $u$, in that order.
\begin{align*}
 V^*\circ(Y_s\otimes u)
 &= (1_{X^{\otimes(n-1)}}\otimes D^*)\circ(1_{X^{\otimes(n-1)}}\otimes w)\circ Y_s\\
 &= \vcenter
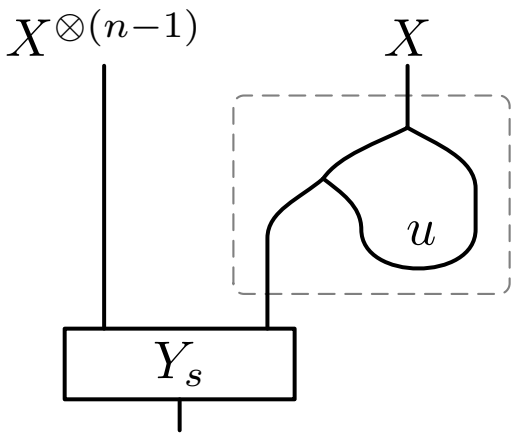
{\hbox{%
    \begin{tikzpicture}[x=.9cm,y=.82cm,line width=.75pt,line cap=round,
                        line join=round,every node/.style={font=\small,inner sep=1.5pt}]
      \draw (-1.22,-.55) rectangle (.47,.02);
      \node at (-.375,-.265) {$Y_s$};
      \draw (-.375,-.80)--(-.375,-.55);
      \draw (-.93,.02)--(-.93,2.14) node[above] {$X^{\otimes(n-1)}$};
      \draw[gray,densely dashed,thin,rounded corners=2pt] (.02,.30) rectangle (2.05,1.90);
      \coordinate (lower) at (.68,1.23);
      \coordinate (upper) at (1.30,1.64);
      \draw (.27,.02)--(.27,.75)
        .. controls (.27,.97) and (.51,1.07) .. (lower);
      \draw (lower) .. controls (.80,1.42) and (1.08,1.52) .. (upper)
        --(1.30,2.14) node[above] {$X$};
      \draw (lower) .. controls (.81,1.12) and (.96,1.01) .. (.96,.82)
        .. controls (.96,.40) and (1.80,.40) .. (1.80,.82)
        --(1.80,1.15) .. controls (1.80,1.39) and (1.51,1.51) .. (upper);
      \node at (1.40,.79) {$u$};
    \end{tikzpicture}}}
  \overset{\eqref{eq:lastleaf}}{=} d^{-1/2}Y_s .
\end{align*}
At the one-leaf tree $1$, the vacuum is represented by $1_X$. Refining this pair by $s$ gives
\[
 \Om=[1,1_X]=[s\circ 1,\,Y_s\circ 1_X]=[s,Y_s].
\]
The map $a\mapsto[s,a]$ from $\Hom(X,X^{\otimes n})$ into $\HH$ preserves inner products. Since $P_s[s,f]=[s,f]$,
\begin{align*}
 \ip{P_s w_s}{[s,f]}
 &= \ip{w_s}{[s,f]}
  = \ip{[T_{\mathrm{ran}},Y_s\otimes u]}{[T_{\mathrm{ran}},V\circ f]}\\
 &= \ip{Y_s\otimes u}{V\circ f}
  = \ip{V^*\circ(Y_s\otimes u)}{f}\\
 &= d^{-1/2}\ip{Y_s}{f}_{\Hom(X,X^{\otimes n})}\\
 &= d^{-1/2}\ip{[s,Y_s]}{[s,f]}_{\HH}
  = d^{-1/2}\ip{\Om}{[s,f]}_{\HH} .
\end{align*}
As $f$ is arbitrary and both $P_s w_s$ and $\Om$ belong to level $s$, it follows that $P_s w_s=d^{-1/2}\Om$.

Take $s_k$ to be the complete binary tree of depth $k$. Every finite tree is refined by $s_k$ for all sufficiently large $k$. Thus for every finite-level vector $x$, the equality $\ip{w_{s_k}}{x}=d^{-1/2}\ip{\Om}{x}$ holds for all sufficiently large $k$. Since these vectors are dense and $\|w_{s_k}\|=1$, we have $w_{s_k}\rightharpoonup d^{-1/2}\Om$. Each $\ketproj{w_{s_k}}$ belongs to $\M$ by conjugating \eqref{eq:rankone} by $\pi(g_{s_k})$. For $x,y\in\HH$ its matrix coefficient converges to
\[
 \ip{x}{w_{s_k}}\ip{w_{s_k}}{y}
 \longrightarrow d^{-1}\ip{x}{\Om}\ip{\Om}{y}.
\]
Thus $d^{-1}\ketproj{\Om}$ is a weak operator limit in $\M$, and $\ketproj{\Om}\in\M$.

Let $S:H_\Om\to\HH$ be a bounded intertwiner, so that $S\rho_d(g)=\pi(g)S$ for every $g\in F$. The orthogonal complement $H_\Om^\perp$ in $\HH$ is invariant because $H_\Om$ is invariant under every $\pi(g)^*=\pi(g^{-1})$. Thus the extension $\widetilde S$ of $S$ by zero on $H_\Om^\perp$ commutes with $\pi(F)$. In particular it commutes with the vacuum projection $P_\Om=\ketproj{\Om}\in\pi(F)''$. Hence
\[
 S\Om=\widetilde S P_\Om\Om=P_\Om\widetilde S\Om\in\mathbb C\Om .
\]
Writing $S\Om=\lambda\Om$, we obtain for every $g\in F$
\[
 S\rho_d(g)\Om=\pi(g)S\Om=\lambda\pi(g)\Om .
\]
The span of these orbit vectors is dense in $H_\Om$, so $S$ is $\lambda$ times the inclusion $H_\Om\hookrightarrow\HH$.

In particular, every operator on $H_\Om$ commuting with $\rho_d(F)$ is scalar. The orthogonal projection onto any closed invariant subspace of $H_\Om$ is therefore either $0$ or the identity, proving irreducibility. Moreover, any intertwiner from $H_\Om$ into $H_\Om^\perp$ must vanish, since its values also lie in $H_\Om$. Thus for $d>2$ the cyclic representation $\rho_d$ occurs with multiplicity one in the full inductive limit $\HH$.

\textbf{Unitary inequivalence}.
Let $d,d'\geq2$ be admissible. Write $\pi_d$ for the representation on the full inductive limit, $\Om_d$ for the through-string vacuum, and $H_{\Om_d}$ for its cyclic subspace, on which $\rho_d$ acts. Let $\sigma:F\to F$ be the endomorphism that places a copy of $g$ on the right half of $[0,1]$. Thus $\sigma(g)(x)=x$ for $0\leq x\leq 1/2$ and $\sigma(g)(x)=(1+g(2x-1))/2$ for $1/2\leq x\leq1$.

By Jones's theorem \cite[Theorem~5.1, p.~425]{Jones}, the operators $\pi_d(\sigma^n(g))$ converge weakly to $\ip{\pi_d(g)\Om_d}{\Om_d}$ times the identity. Taking matrix coefficients on $H_{\Om_d}$ gives the same scalar limit for $\rho_d$. For the generator $A$, the vacuum coefficient computed in \cite[Example~4.1, p.~13]{AJ} gives
\[
 t_d:=\ip{\pi_d(A)\Om_d}{\Om_d}=\frac{d-2}{d-1},\qquad
 \rho_d(\sigma^n(A))\xrightarrow[n\to\infty]{\mathrm{WOT}} t_d I_{H_{\Om_d}} .
\]
If $W:H_{\Om_d}\to H_{\Om_{d'}}$ is a unitary intertwiner, then for every $n$,
\[
 W\rho_d(\sigma^n(A))W^*=\rho_{d'}(\sigma^n(A)).
\]
Passing to the weak limits gives $t_d I_{H_{\Om_{d'}}}=t_{d'} I_{H_{\Om_{d'}}}$. Since $t_d=1-(d-1)^{-1}$ is strictly increasing for $d\geq2$, it follows that $d=d'$. Conversely, equal parameters give the same representation up to unitary equivalence.
\end{proof}

\end{document}